\documentclass[a4paper,USenglish,numberwithinsect]{lipics-v2021}
\pdfoutput=1
\IfFileExists{arxiv.flag}{\hideLIPIcs\nolinenumbers}{}
\usepackage{tikz}
\usetikzlibrary{calc}

\newtheorem{fact}[theorem]{Fact}
\newtheorem{thmx}{Theorem}

\newcommand{\N}{\mathbb{N}}
\newcommand{\Z}{\mathbb{Z}}

\newcommand{\R}{\mathbb{R}}
\newcommand{\lang}{\mathcal{L}_{\alpha,\beta}}
\newcommand{\struct}{\langle \Z; 0, 1, <, +, \alpha^\N, \beta^\N \rangle}
\newcommand{\doi}[1]{\href{https://doi.org/#1}{\nolinkurl{doi:#1}}}
\newcommand{\arxiv}[1]{\href{https://arxiv.org/abs/#1}{\nolinkurl{arXiv:#1}}}

\title{The \texorpdfstring{$\exists\forall$}{EA} fragment of Presburger arithmetic with two power predicates is undecidable}
\author{Sean Reid}{Department of Mathematics and Statistics, San Jose State University, San Jose, CA, USA}{sean.reid@sjsu.edu}{https://orcid.org/0009-0005-2436-9376}{}
\authorrunning{S. Reid}
\Copyright{Sean Reid}
\ccsdesc[500]{Theory of computation~Logic}
\ccsdesc[300]{Theory of computation~Computability}
\keywords{Presburger arithmetic, power predicates, undecidability, two-counter machines, linear forms in logarithms, irrational rotation}
\supplementdetails[subcategory={Lean}, linktext={github.com/sean-reid/PresburgerPowers}, cite=presburgerpowers]{Software}{https://github.com/sean-reid/PresburgerPowers}

\EventEditors{Pablo Barcel\'o and Alexandra Silva}
\EventNoEds{2}
\EventLongTitle{Symposium on Logic in Computer Science (LICS 2027)}
\EventShortTitle{LICS 2027}
\EventAcronym{LICS}
\EventYear{2027}
\EventDate{June 21--24, 2027}
\EventLocation{Montreal, Canada}
\EventLogo{}
\SeriesVolume{}

\begin{document}
\maketitle
\begin{abstract}
Let $\alpha,\beta>1$ be multiplicatively independent integers. The true sentences with two alternating quantifier blocks in the first-order theory of $\langle\mathbb{Z};0,1,<,+,\alpha^{\mathbb{N}},\beta^{\mathbb{N}}\rangle$ form an undecidable set, already among the sentences with two existential powers of $\beta$ followed by five universal powers of $\beta$ and two universal powers of $\alpha$. A computable map sends each two-counter machine to such a sentence, true exactly when the machine halts from $(0,0,0)$, and the true sentences with this prefix form a $\Sigma_1$-complete set. This settles a case left open by Karimov, Luca, Nieuwveld, Ouaknine and Worrell.
\end{abstract}

\section{Introduction}

Presburger arithmetic, the first-order theory of $\langle\Z;0,1,<,+\rangle$, is decidable \cite{presburger}, and so is its expansion by the set $\gamma^\N$ of powers of one integer $\gamma>1$ \cite{semenov80}. With the powers of two multiplicatively independent integers $\alpha,\beta>1$, such as $2$ and $3$, the theory becomes undecidable \cite{hs}, and the question is how many alternations of quantifiers the undecidability needs. Karimov, Luca, Nieuwveld, Ouaknine and Worrell \cite{klnow} proved the existential sentences of $\struct$ decidable and the sentences with three alternating quantifier blocks undecidable, and left open in Section~3 the sentences with two blocks, $\exists\bar x\,\forall\bar y\,\varphi$ with $\varphi$ quantifier-free and their negations; Karimov, Nieuwveld and Ouaknine \cite{kno} restate the problem. Theorem~\ref{thmA} shows that two blocks suffice.

\begin{thmx}\label{thmA}
Let $\alpha,\beta>1$ be multiplicatively independent integers. There is a computable map from two-counter machines $M$ to sentences
\[ \Phi_M:\qquad \exists Y_0,Y_s\in\beta^\N\ \ \forall\bar Y\in(\beta^\N)^5\ \ \forall\bar A\in(\alpha^\N)^2\ \ \varphi_M(Y_0,Y_s,\bar Y,\bar A), \]
with $\varphi_M$ quantifier-free in $\{0,1,<,+\}$, such that $\Phi_M$ holds if and only if $M$ halts from $(0,0,0)$. Consequently the true two-block sentences of $\lang$ form an undecidable set, already among the sentences $\exists^2\forall^7$ with the sorts displayed and among their negations $\forall^2\exists^7$.
\end{thmx}

The map reduces the halting problem for two-counter machines (Fact~\ref{fact:minsky}) to the truth of these sentences, and by Corollary~\ref{cor:und-sigma} the true sentences with this prefix form a $\Sigma_1$-complete set. By Remark~\ref{rem:und-order} the theorem also holds with $\alpha$ and $\beta$ exchanged. Section~\ref{sec:open} lists the two-block classes settled; those whose outer block is a single power variable are not settled here.

Powers of one base are automatic. In $\langle\N;+,V_k\rangle$, where $V_k(n)$ is the largest power of $k$ dividing $n$, the powers of $k$ are the fixed points of $V_k$, and the definable sets are exactly those recognised by finite automata reading base-$k$ digits, so the theory is decidable \cite{bhmv}; the Walnut prover decides statements about automatic sequences on this basis \cite{shallit}. With two multiplicatively independent bases the theory of $\langle\N;+,V_k,V_l\rangle$ is undecidable as well \cite{villemaire}, and decidability is known for some fragments, such as the existential fragment of B\"uchi arithmetic in two coprime bases \cite{nieuwveld}.

The existential block names two powers $Y_0<Y_s$ of $\beta$ that delimit a halting run, and the universal block checks the run. Multiplication is not definable in $\struct$ \cite{schulz}, but comparisons with powers of $\beta$ read the leading base-$\beta$ digits of a number, as in \cite[Section~3]{hs}, and each power $Y=\beta^n$ comes with a number of its own, its gap $A-Y$ to the next power $A$ of $\alpha$. The run is a chain of powers of $\beta$ between $Y_0$ and $Y_s$. The gap of each element has its leading digit at the exponent of its predecessor in the chain and, below the exponent of $Y_0$, three digits $1$ whose positions give the state and the two counters (Figure~\ref{fig:digits}). The universal block reads these digits from the element and $Y_0$ alone, and checks that $Y_s$ carries the halting state, that the first element carries the configuration one step after $(0,0,0)$, and that every other element follows its predecessor by one step of the machine. In \cite[Section~8]{klnow} consecutiveness of two elements is stated with a quantifier; here each element names its predecessor, and the third block is gone. For the converse, a halting run needs powers of $\beta$ whose gaps carry exactly the prescribed digits, while no other power between $Y_0$ and $Y_s$ carries a valid code. The gap of $\beta^n$, divided by $\beta^n$, depends only on the fractional part of $n\log_\alpha\beta$, each prescribed code is a short interval of the circle, Dirichlet's theorem brings the orbit into each interval in turn, and lower bounds for linear forms in logarithms \cite{matveev} keep it out of the others (Sections~\ref{sec:und-avoid} and \ref{sec:und-complete}).

Theorem~\ref{thmA} and Corollary~\ref{cor:und-sigma} are formalized in Lean~4 with Mathlib \cite{presburgerpowers}. The formal sentence follows \eqref{eq:PhiM} atom by atom, its matrix is built as a quantifier-free formula over $\{0,1,<,+\}$ by a computable map, and the proofs of Sections~\ref{sec:und-sound} to \ref{sec:und-complete} are checked. Three cited results enter as hypotheses: the bound of Lemma~\ref{lem:baker}, which rests on Matveev's theorem; Minsky's theorem, in the form used in Fact~\ref{fact:minsky} and Corollary~\ref{cor:und-sigma}; and \cite[Theorem~1]{klnow}, used only for the upper bound in Corollary~\ref{cor:und-sigma}.

The undecidability of \cite{hs} is for $\langle\N;+,\alpha^\N,\beta^\N\rangle$, which $\struct$ interprets; Hieronymi, Reitmeir and Wang \cite{hrw} proved the theory of $\langle\Z;+,\alpha^\N,\beta^\N\rangle$ without the order decidable. Karimov, Nieuwveld and Ouaknine \cite{kno} derive undecidability for many expansions of $\langle\N;+\rangle$ and $\langle\N;<\rangle$ from the proof in \cite{hs}. The undecidable sentences of \cite[Section~8]{klnow} are $\exists X\,\forall Y\,(\chi\rightarrow\Phi)$ with six powers of $\alpha$ and four of $\beta$ in $X$ and twelve and six in $Y$; $\chi$ contains the formula saying that two elements are consecutive, whose universal quantifier becomes a third, existential block of two powers of $\alpha$ and one of $\beta$ after prenexing. Theorem~\ref{thmA} uses nine power variables against thirty-one after the same relativisation.

\section{Preliminaries}\label{sec:prelim}

Throughout, $\alpha,\beta>1$ are multiplicatively independent integers, $\theta = \log_\alpha \beta$ is irrational, and $\lang$ is the first-order language of the structure \mbox{$\struct$}. For real $t$, $\{t\}$ is its fractional part and $\|t\|$ its distance to the nearest integer; the circle $\R/\Z$ is identified with $[0,1)$. Every atomic formula of $\lang$ is equivalent to $t>0$, $t=0$, $t\in\alpha^\N$ or $t\in\beta^\N$ (power atoms) for an integer linear term $t$. Here $\gamma^\N=\{\gamma^n:n\in\N\}$ contains $1$. Results imported from \cite{klnow} transfer under either reading of the symbol there, by splitting $t\in\gamma^\N$ into $t=1$ and $t\in\gamma^\N\setminus\{1\}$ and shifting exponents by one. A \emph{two-block sentence} is $\forall\bar y\,\exists\bar x\,\varphi(\bar x,\bar y)$ with $\varphi$ quantifier-free, or the negation of one. Every constant below is computable from $\alpha$, $\beta$ and the data named at its introduction, and the \emph{height} of a rational $u/v$ in lowest terms with $v\ge1$ is $\max(|u|,v)$.

Fact~\ref{fact:semenov} is \cite[Theorem~3 and Corollary~2]{semenov80}; see also \cite{cherlinpoint}.
\begin{fact}\label{fact:semenov}
For $\gamma>1$ the theory of $\langle\N;0,1,<,+,\gamma^\N\rangle$ is decidable, hence so is that of $\langle\Z;0,1,<,+,\gamma^\N\rangle$, which it interprets (an integer as a difference of two naturals).
\end{fact}

Lemma~\ref{lem:baker} specialises Matveev's theorem on linear forms in logarithms \cite{matveev}, in the form for rational numbers stated as \cite[Theorem~3]{klnow}; the theorem of Baker and W\"ustholz \cite{bw} gives an explicit bound of the same kind.
\begin{lemma}\label{lem:baker}
There is a computable $c_B\ge1$, depending on $\alpha$ and $\beta$, such that for every rational $r>0$ of height at most $N_0\ge2$ and all integers $k,n$ with $|k|,|n|\le N$, $N\ge2$, $|k\ln\alpha-n\ln\beta+\ln r|\ge\exp(-c_B\ln N_0\ln N)$ unless the left side is $0$.
\end{lemma}
\begin{proof}
Theorem~3 of \cite{klnow} states: for nonzero rationals $\gamma_1,\dots,\gamma_s$ and integers $b_1,\dots,b_s$, with $B=\max(1,|b_1|,\dots,|b_s|)$, $A_i=\max(h(\gamma_i),|\ln\gamma_i|,0.16)$ and $h$ the logarithm of the height, a nonzero $\Lambda=\gamma_1^{b_1}\cdots\gamma_s^{b_s}-1$ satisfies $\ln|\Lambda|>-1.4\cdot30^{s+3}s^{4.5}(1+\ln(sB))A_1\cdots A_s$. Take $s=3$, $(\gamma_1,\gamma_2,\gamma_3)=(\alpha,\beta,r)$ and $(b_1,b_2,b_3)=(k,-n,1)$; then $B\le N$, $A_1=\ln\alpha$, $A_2=\ln\beta$, $A_3\le\ln N_0$, and $1+\ln(3B)\le5\ln N$, so $|\Lambda|\ge\exp(-C\ln N_0\ln N)$ with $C=7\cdot30^6\cdot3^{4.5}\ln\alpha\ln\beta$ whenever $\Lambda\ne0$. The form in the lemma is $\ln(1+\Lambda)$, nonzero iff $\Lambda$ is; its absolute value is at least $2|\Lambda|/3$ when $|\Lambda|\le1/2$ and at least $\ln(3/2)$ otherwise, and both exceed $\exp(-(C+2)\ln N_0\ln N)$ as $\ln N_0\ln N\ge(\ln2)^2$. So $c_B=C+2$ works.
\end{proof}

Lemma~\ref{lem:baker} with $r=1$ and $N_0=2$ gives $|k\ln\alpha-n\ln\beta|\ge N^{-c_B\ln2}$ for $|k|,|n|\le N$, so $\theta$ has the computable irrationality measure $\mu=1+c_B\ln2$ with $c_\mu=(\theta+2)^{1-\mu}/\ln\alpha$: for $m\ge1$ take $n=m$, $k$ the integer nearest to $m\theta$ and $N=\lceil(\theta+1)m\rceil\le(\theta+2)m$, and divide by $\ln\alpha$, which gives
\begin{equation}\label{eq:measure}
\|m\theta\|\ge c_\mu\,m^{1-\mu}\qquad(m\ge1).
\end{equation}

A \emph{two-counter machine} $M$ has the states $0,\dots,R-1$ for some $R\ge2$, with start state $0$ and halting state $R-1$; each state $q<R-1$ carries one instruction $\mathrm{INC}_i(q,r)$ or $\mathrm{DEC}_i(q,r,r')$ with $i\in\{1,2\}$ and $r,r'<R$. A \emph{configuration} is a triple $(q,c_1,c_2)$ with $q<R$ and $c_1,c_2\in\N$. The step map $f$, defined for $q<R-1$, sends $(q,c_1,c_2)$ under $\mathrm{INC}_i(q,r)$ to $(r,\bar c)$ with $c_i$ raised by one, and under $\mathrm{DEC}_i(q,r,r')$ to $(r,\bar c)$ if $c_i=0$ and to $(r',\bar c)$ with $c_i$ lowered by one if $c_i>0$. A machine whose start state is its halting state is brought into this convention by adding a fresh start state carrying $\mathrm{DEC}_1$ with both targets the old one, which preserves halting. $M$ \emph{halts from $(0,0,0)$} if the run $(0,0,0),f(0,0,0),\dots$ reaches state $R-1$; since $0\ne R-1$, a halting run has at least one step.
Fact~\ref{fact:minsky} follows from \cite[Theorem~Ia]{minsky61}.
\begin{fact}\label{fact:minsky}
The set of two-counter machines that halt from $(0,0,0)$ is undecidable.
\end{fact}
\begin{proof}
Theorem Ia of \cite{minsky61} gives, for every partial recursive function $T$, a program in the instructions $\mathrm{INC}_i$ and $\mathrm{DEC}_i$ that, started with $2^n$ in the first counter and $0$ in the second, stops, with $2^{T(n)}$ in the first counter, exactly when $T(n)$ is defined. Fix $T$ with undecidable domain. For each $n$ the machine that first runs $2^n$ instructions $\mathrm{INC}_1$ from $(0,0,0)$ and then that program halts from $(0,0,0)$ iff $T(n)$ is defined, and this machine is computable from $n$.
\end{proof}

\section{The theorem}\label{sec:und}

Relativising each quantified variable to its sort keeps the two blocks in the unsorted language and puts the power atoms in the matrix, so Theorem~\ref{thmA} is a statement about sentences of $\lang$; its sentence $\Phi_M$ is the one displayed in \eqref{eq:PhiM}, with $R$ the number of states of $M$.

\begin{corollary}\label{cor:und-sigma}
Let $\alpha,\beta>1$ be multiplicatively independent integers. The set of true sentences
\[ \exists Y_0,Y_s\in\beta^\N\,\forall\bar Y\in(\beta^\N)^5\,\forall\bar A\in(\alpha^\N)^2\,\varphi , \]
with $\varphi$ quantifier-free in $\{0,1,<,+\}$, is $\Sigma_1$-complete under many-one reductions, and the set of true sentences $\forall Y_0,Y_s\,\exists\bar Y\,\exists\bar A\,\neg\varphi$ with the same sorts is $\Pi_1$-complete; in particular both sets are undecidable.
\end{corollary}
\begin{proof}
A sentence with the first prefix is true iff some pair of powers of $\beta$, substituted for $Y_0,Y_s$, makes the universal sentence $\forall\bar Y\,\forall\bar A\,\varphi$ true. That sentence is true iff its negation, an existential sentence of $\lang$, is false, which is decidable by \cite[Theorem~1]{klnow}. So the set has the form $\{\sigma:\exists c\,D(\sigma,c)\}$ with $D$ decidable and is $\Sigma_1$. The computable map $M\mapsto\Phi_M$ of Theorem~\ref{thmA} sends the halting machines into the set and the other machines into its complement, and the halting set is $\Sigma_1$-hard, as the proof of Fact~\ref{fact:minsky} reduces the domain of any partial recursive function to it, in particular a $\Sigma_1$-complete domain. Negation is a computable bijection from the sentences with the first prefix onto those with the second that exchanges truth and falsity, so the true sentences with the second prefix are the complement of a $\Sigma_1$-complete set under a computable bijection and form a $\Pi_1$-complete set.
\end{proof}

Section~\ref{sec:und-sentence} gives the sentence, Section~\ref{sec:und-sound} reads a halting run off a true $\Phi_M$, and Sections~\ref{sec:und-avoid} and \ref{sec:und-complete} build witnesses for a halting run from Lemma~\ref{lem:baker} and Dirichlet's theorem for the rotation by $\theta$.

\section{The sentence}\label{sec:und-sentence}
\begin{figure}[ht]
\centering
\begin{tikzpicture}[x=0.84cm,y=1cm,cell/.style={draw,minimum size=0.7cm,inner sep=0pt},lab/.style={font=\small},ex/.style={font=\scriptsize,anchor=north}]
\foreach \i/\t in {0/1,1/0,3/1,4/0,6/1,8/1,9/0,10/$\cdot$,11/$\cdot$,12/$\cdot$}
  \node[cell] at (\i,0) {\t};
\foreach \i in {2,5,7}
  \node at (\i,0) {$\cdots$};
\foreach \i/\n in {0/C,3/S_q,6/X_1,8/X_2}
  \node[lab] at (\i,0.7) {$\n$};
\node[lab] at (11,0.7) {$l$};
\foreach \i/\e in {0/n_0{+}d{-}e,3/n_0{-}3{-}q,6/n_0{-}4{-}R{-}c_1}
  \node[ex] at (\i,-0.4) {$\e$};
\node[ex] at (8.6,-0.4) {$n_0{-}5{-}R{-}c_1{-}c_2$};
\end{tikzpicture}
\caption{The base-$\beta$ digits of $g=A-Y$ for a tagged $Y$, most significant on the left. The four $1$s are $C$, $S_q$, $X_1$ and $X_2$, with $c_2$ zeros between $X_1$ and $X_2$, and the digit below $X_2$ is $0$ and the rest of $l$ is free; $c_1$ is the distance of $X_1$ below the fixed exponent $n_0-4-R$, and $c_2$ the distance of $X_2$ below the place one under $X_1$.}\label{fig:digits}
\end{figure}
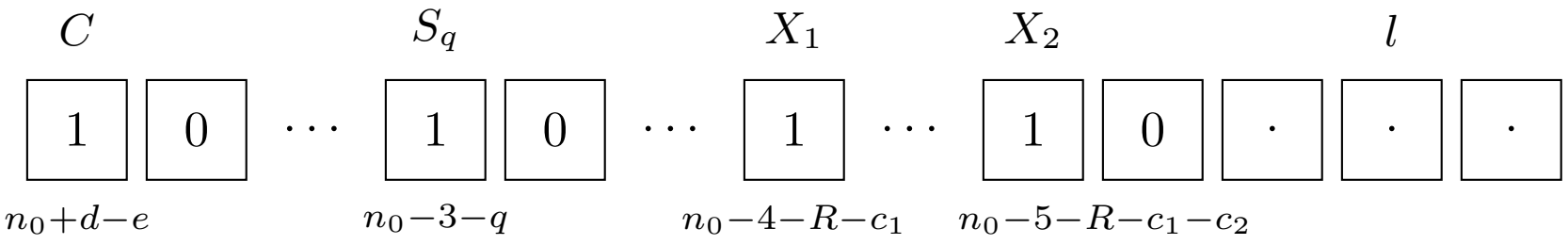

Let $M$ have $R$ states. The variables $Y_0$, $Y_s$, $Y'$, $C$, $D_1$, $D_2$, $C_2$ range over $\beta^\N$ and $A$, $A_2$ over $\alpha^\N$. The formulas below take arguments $Y,C\in\beta^\N$ and $A\in\alpha^\N$, depend on $Y_0$, which is suppressed, and are instantiated by $(Y',A,C)$ and by $(C,A_2,C_2)$. Write $g=A-Y$ and, for a state $q<R$,
\[ S_q=Y_0\beta^{-3-q},\qquad r_q=g-C-S_q,\qquad \rho_q=\beta r_q+1-D_1 . \]
The formula $\det(Y;A,C)$ is $Y<A\le\alpha Y\wedge C\le g<\beta C$, the formula $\mathrm{state}_q(Y;A,C)$ is $S_q\le g-C<2S_q$, the formula $\det\nolimits_q(Y;A,C,D_1,D_2)$ is $r_q<D_1\le\beta r_q+1\wedge\rho_q<D_2\le\beta\rho_q+1$, and for terms $X_1,X_2$ the formula $\mathrm{Pat}_q(Y;A,C,X_1,X_2)$ is the conjunction of $Y_0\le C<Y$, $\beta^{3+R}r_q<Y_0$, $\beta X_2\le X_1$, $X_1+X_2\le r_q$ and $\beta(r_q-X_1-X_2)<X_2$. In the sentence $X_1$, $X_2$ are $\beta^{\nu}D_1$, $\beta^{\nu'}D_2$ with $\nu\in\{-1,0,1\}$ and $\nu'\in\{-2,-1,0,1\}$; every atom is multiplied through by the power of $\beta$ that clears its denominators, and once $Y_0\ge\beta^{2+R}$, which the sentence demands, every $S_q$ is a power of $\beta$ and every $r_q$ an integer. Lemma~\ref{lem:read} shows that $\det$ fixes $A$ and $C$ from $Y$, that $\mathrm{Pat}_q$ describes $g$ as $C$ plus three smaller powers of $\beta$ and a remainder (Figure~\ref{fig:digits}), and that $\mathrm{state}_q$ and $\det\nolimits_q$ recover $q$, $\beta X_1$ and $\beta^2X_2$ from $g$ alone.

A \emph{row with target} $q$ is an instruction at a state $q'$ with a branch of it that leads to $q$: $\mathrm{INC}_i(q',q)$, the zero branch of $\mathrm{DEC}_i(q',q,\cdot)$ or the nonzero branch of $\mathrm{DEC}_i(q',\cdot,q)$. Its formula is $Z\wedge\mathrm{Pat}_{q'}(C;A_2,C_2,\beta^{\nu}D_1,\beta^{\nu'}D_2)$, where $(\nu,\nu',Z)$ is $(1,1,\top)$ for $\mathrm{INC}_1$, $(0,1,\top)$ for $\mathrm{INC}_2$, $(0,0,\beta^{4+R}D_1=Y_0)$ for the zero branch of $\mathrm{DEC}_1$, $(-1,-1,\top)$ for its nonzero branch, $(0,0,\beta D_2=D_1)$ for the zero branch of $\mathrm{DEC}_2$ and $(0,-1,\top)$ for its nonzero branch. By Lemma~\ref{lem:read}(b), $\mathrm{Pat}_{q'}(C;A_2,C_2,\beta^{\nu}X_1,\beta^{\nu'}X_2)$ says that $C$ encodes $(q',c_1-\nu,c_2+\nu-\nu')$ when $Y$ encodes $(q,c_1,c_2)$, so the step from the predecessor raises the first counter by $\nu$ and the second by $\nu'-\nu$. For $\mathrm{INC}_1(q',q)$, $(\nu,\nu')=(1,1)$ asks that the predecessor's first counter digit sit one place higher, $c_1-1$, and its second counter digit at the same distance below the first, $c_2$. The formula $\mathrm{Pred}_q(C;A_2,C_2,D_1,D_2)$ is the disjunction of the formulas of the rows with target $q$, false if there is none. The formula $\mathrm{Init}_q(D_1,D_2)$ is $\beta^{5+R}D_1=Y_0\wedge\beta D_2=D_1$ if the instruction at state $0$ is $\mathrm{INC}_1(0,q)$, $\beta^{4+R}D_1=Y_0\wedge\beta^2D_2=D_1$ if it is $\mathrm{INC}_2(0,q)$, $\beta^{4+R}D_1=Y_0\wedge\beta D_2=D_1$ if it is $\mathrm{DEC}_1(0,q,\cdot)$ or $\mathrm{DEC}_2(0,q,\cdot)$, and false otherwise. The sentence is
\begin{equation}\label{eq:PhiM}
\begin{aligned}
&\Phi_M:\quad \exists Y_0,Y_s\in\beta^\N\ \ \forall Y',C,D_1,D_2,C_2\in\beta^\N\ \ \forall A,A_2\in\alpha^\N\\
&\quad\big[\ \beta^{2+R}\le Y_0<Y_s\ \wedge\ \big(Y'=Y_s\wedge\det(Y';A,C)\rightarrow\mathrm{state}_{R-1}(Y';A,C)\big)\\
&\quad\ \wedge\ \big(Y'=Y_s\wedge\det(Y';A,C)\wedge\mathrm{state}_{R-1}(Y';A,C)\\
&\qquad\qquad\wedge\det\nolimits_{R-1}(Y';A,C,D_1,D_2)\rightarrow\mathrm{Pat}_{R-1}(Y';A,C,\beta^{-1}D_1,\beta^{-2}D_2)\big)\\
&\quad\ \wedge\ \textstyle\bigwedge_{q<R}\big(Y_0<Y'\le Y_s\wedge\det(Y';A,C)\wedge\det(C;A_2,C_2)\\
&\qquad\qquad\wedge\mathrm{Pat}_q(Y';A,C,D_1,D_2)\rightarrow(C=Y_0\rightarrow\mathrm{Init}_q(D_1,D_2))\\
&\qquad\qquad\wedge(C>Y_0\rightarrow\mathrm{Pred}_q(C;A_2,C_2,D_1,D_2))\big)\big] .
\end{aligned}
\end{equation}
The prefix has two existential and seven universal variables, five of sort $\beta^\N$ and two of sort $\alpha^\N$; the matrix is a Boolean combination of linear atoms with integer coefficients of absolute value at most $\max(\alpha,\beta^{5+R})$, the largest being $\beta^{5+R}$ in $\mathrm{Init}_q$ for $\mathrm{INC}_1$ and $(\beta+1)\beta^{1+R}$ in the last atom of $\mathrm{Pat}_{q'}$ with $\nu'=1$ and $q'=R-2$ once $\beta^{2+q'}$ clears the denominators, hence quantifier-free in $\{0,1,<,+\}$ once a constant multiple is written as a sum.

\section{Soundness}\label{sec:und-sound}
Throughout Sections~\ref{sec:und-sound} to \ref{sec:und-complete}, $Y_0=\beta^{n_0}$ with $n_0\ge2+R$, so that every $S_q$ is a power of $\beta$ and every $r_q$ an integer, and $Y=\beta^{n_0+d}$ with $d\ge0$.

\begin{lemma}\label{lem:read}
Let $A\in\alpha^\N$, $C\in\beta^\N$, $g=A-Y$ and $q<R$.
(a) $\det(Y;A,C)$ holds iff $A$ is the power of $\alpha$ in $(Y,\alpha Y]$ and $C$ the leading power of $\beta$ in $g$; exactly one pair $(A,C)$ satisfies it.
(b) Let $X_1,X_2$ be integer powers of $\beta$, negative exponents allowed. Then $\mathrm{Pat}_q(Y;A,C,X_1,X_2)$ holds iff $Y_0\le C<Y$ and there are integers $c_1,c_2\ge0$ with $X_1=Y_0\beta^{-4-R-c_1}$, $X_2=X_1\beta^{-1-c_2}$ and $0\le r_q-X_1-X_2<X_2/\beta$; in that case $X_2\ge1$, so $n_0\ge5+R+c_1+c_2$ and $X_1,X_2\in\beta^\N$.
(c) If $\mathrm{Pat}_q(Y;A,C,X_1,X_2)$ holds as in (b), then $X_1$ is the leading power of $\beta$ in $r_q$ and $X_2$ that in $r_q-X_1$; no $q'\ne q$ and integer powers $X_1',X_2'$ of $\beta$ satisfy $\mathrm{Pat}_{q'}(Y;A,C,X_1',X_2')$; and $\mathrm{state}_q(Y;A,C)$ and $\det\nolimits_q(Y;A,C,\beta X_1,\beta^2X_2)$ hold.
(d) If $\mathrm{state}_q(Y;A,C)$ holds, exactly one pair $(D_1,D_2)\in(\beta^\N)^2$ satisfies $\det\nolimits_q(Y;A,C,D_1,D_2)$.
\end{lemma}
\begin{proof}
(a) The interval $(Y,\alpha Y]$ contains exactly one power of $\alpha$; then $g\ge1$, and $C\le g<\beta C$ says that $C$ is the leading power of $\beta$ in $g$.

(b) Let $\mathrm{Pat}_q$ hold and $l=r_q-X_1-X_2$, so that $0\le l<X_2/\beta$. If $X_2<1$ then $X_2+l<2X_2\le2\beta^{-1}$, so either $X_1\ge1$ and the integer $r_q-X_1=X_2+l$ lies in $(0,1)$, or $X_1\le\beta^{-1}$ and the integer $r_q<\beta^{-1}+2\beta^{-2}\le1$ lies in $(0,1)$; so $X_2\ge1$ and $X_1\ge\beta X_2\ge\beta$. Then $X_1\le r_q<Y_0\beta^{-3-R}$ and $\beta X_2\le X_1$ give $X_1=Y_0\beta^{-4-R-c_1}$ and $X_2=X_1\beta^{-1-c_2}$ with $c_1,c_2\ge0$, and $X_2\ge1$ gives $n_0\ge5+R+c_1+c_2$. Conversely, given $c_1,c_2$ as stated, $r_q=X_1+X_2+l<2X_1\le\beta X_1\le Y_0\beta^{-3-R}$ gives the second atom, and the other atoms restate the conditions.

(c) From $X_2\le X_2+l<2X_2\le\beta X_2\le X_1$ we get $X_1\le r_q<2X_1$ and $X_2\le r_q-X_1<2X_2$. The atoms $X_1'+X_2'\le r_{q'}$ and $\beta^{3+R}r_{q'}<Y_0$ of $\mathrm{Pat}_{q'}$ put $g-C=S_{q'}+r_{q'}$ in $[S_{q'},S_{q'}+Y_0\beta^{-3-R})$, a subset of $[S_{q'},S_{q'}(1+\beta^{-1}))$, and these intervals are disjoint for distinct $q'$ because $S_{q'-1}=\beta S_{q'}$. Next, $0\le r_q<2X_1\le\beta X_1\le Y_0\beta^{-3-R}\le S_q/\beta$ gives $\mathrm{state}_q$. Finally $r_q<\beta X_1\le\beta r_q+1$, and $\rho_q=\beta r_q+1-\beta X_1=\beta(X_2+l)+1$ with $\beta l\le X_2-1$, as $l$ is an integer, so $\beta X_2<\rho_q\le(\beta+1)X_2<\beta^2X_2\le\beta\rho_q+1$.

(d) For an integer $u\ge0$ the atoms $u<X\le\beta u+1$ hold for exactly one $X\in\beta^\N$, the least power of $\beta$ exceeding $u$: it is $1$ when $u=0$ and at most $\beta u$ otherwise, while the next power is at least $\beta(u+1)>\beta u+1$. Apply this to $u=r_q$, an integer in $[0,S_q)$ by $\mathrm{state}_q$, and then to $u=\rho_q$, an integer with $\rho_q\ge0$ because $D_1\le\beta r_q+1$.
\end{proof}

Call $Y$ \emph{tagged in state} $q$ \emph{with block} $(A,C,X_1,X_2)$ if $X_1,X_2\in\beta^\N$ and $\det(Y;A,C)$ and $\mathrm{Pat}_q(Y;A,C,X_1,X_2)$ hold, and \emph{tagged} if it is tagged in some state. No $Y\le Y_0$ is tagged, because the atom $Y_0\le C<Y$ then fails. By Lemma~\ref{lem:read}(a),(c) the state and the block of a tagged $Y$ are unique; $C$ is its \emph{pointer}, and $\mathrm{dec}(Y)=(q,c_1,c_2)$, with $c_1,c_2$ from Lemma~\ref{lem:read}(b), is the configuration $Y$ encodes, as in Figure~\ref{fig:digits}.

\begin{lemma}\label{lem:trans}
Suppose that $Y$ is tagged in state $q$ with block $(A,C,X_1,X_2)$, that $\mathrm{dec}(Y)=(q,c_1,c_2)$, and that $\det(C;A_2,C_2)$ holds. Then $\mathrm{Init}_q(X_1,X_2)$ holds iff $(q,c_1,c_2)=f(0,0,0)$, and $\mathrm{Pred}_q(C;A_2,C_2,X_1,X_2)$ holds iff $C$ is tagged in a state below $R-1$ and $f(\mathrm{dec}(C))=(q,c_1,c_2)$.
\end{lemma}
\begin{proof}
The equations $\beta^{4+R}X_1=Y_0$, $\beta^{5+R}X_1=Y_0$, $\beta X_2=X_1$ and $\beta^2X_2=X_1$ say $c_1=0$, $c_1=1$, $c_2=0$ and $c_2=1$, because $X_1=Y_0\beta^{-4-R-c_1}$ and $X_2=X_1\beta^{-1-c_2}$; comparing the three forms of $\mathrm{Init}_q$ with $f(0,0,0)$ under each instruction at state $0$ gives the first claim. For the second, $C\ge Y_0$ is a power of $\beta$, and Lemma~\ref{lem:read}(b) at $C$ reads $\mathrm{Pat}_{q'}(C;A_2,C_2,\beta^{\nu}X_1,\beta^{\nu'}X_2)$ as: $C$ is tagged in state $q'$ with $\mathrm{dec}(C)=(q',c_1-\nu,c_2+\nu-\nu')$, false when a coordinate is negative. With $Z$ and the six values of $(\nu,\nu')$, the formula of a row holds iff $C$ is tagged in state $q'$ and $\mathrm{dec}(C)$ is $(q',c_1-1,c_2)$, $(q',c_1,c_2-1)$, $(q',0,c_2)$ with $c_1=0$, $(q',c_1+1,c_2)$, $(q',c_1,0)$ with $c_2=0$ or $(q',c_1,c_2+1)$ respectively. That is, the formula holds iff the instruction at $q'$ sends $\mathrm{dec}(C)$ to $(q,c_1,c_2)$ along the branch of the row. As the rows with target $q$ list every instruction and branch leading to $q$, $\mathrm{Pred}_q$ holds iff $C$ is tagged in a state $q'<R-1$ with $f(\mathrm{dec}(C))=(q,c_1,c_2)$.
\end{proof}

\begin{lemma}\label{lem:clause}
Let $\beta^{2+R}\le Y_0<Y_s$. Then $\Phi_M$ holds at $Y_0,Y_s$ iff $Y_s$ is tagged in state $R-1$ and every tagged $Y'\in(Y_0,Y_s]$, with pointer $C$, satisfies: $\mathrm{dec}(Y')=f(0,0,0)$ if $C=Y_0$, and $C$ is tagged in a state below $R-1$ with $\mathrm{dec}(Y')=f(\mathrm{dec}(C))$ if $C>Y_0$.
\end{lemma}
\begin{proof}
Suppose $\Phi_M$ holds. Instantiate $Y'=Y_s$ and $(A,C)$ by Lemma~\ref{lem:read}(a) at $Y_s$; the second clause gives $\mathrm{state}_{R-1}(Y_s;A,C)$, so by (d) some $(D_1,D_2)$ satisfies $\det\nolimits_{R-1}$; instantiating it, the third clause gives $\mathrm{Pat}_{R-1}$ at $X_1=\beta^{-1}D_1$ and $X_2=\beta^{-2}D_2$, which lie in $\beta^\N$ by (b), so $Y_s$ is tagged in state $R-1$. Next let $Y'\in(Y_0,Y_s]$ be tagged in state $q$ with block $(A,C,X_1,X_2)$, and instantiate these, $D_1=X_1$, $D_2=X_2$ and $(A_2,C_2)$ by (a) at $C$. The antecedent of the clause for $q$ holds, and $Y_0\le C<Y'$, so the consequent gives $\mathrm{Init}_q(X_1,X_2)$ if $C=Y_0$ and $\mathrm{Pred}_q(C;A_2,C_2,X_1,X_2)$ if $C>Y_0$, and Lemma~\ref{lem:trans} turns each into the claim.

Conversely let $(A_s,C_s,X_1,X_2)$ be the block of $Y_s$. In the second clause $\det(Y_s;A,C)$ forces $(A,C)=(A_s,C_s)$ by (a), and $\mathrm{state}_{R-1}(Y_s;A_s,C_s)$ holds by (c). In the third clause the atoms $\det\nolimits_{R-1}$ force $(D_1,D_2)=(\beta X_1,\beta^2X_2)$ by (c) and (d), and then the consequent is $\mathrm{Pat}_{R-1}(Y_s;A_s,C_s,X_1,X_2)$, which holds. In the clause for $q$ the antecedent says that $Y'\in(Y_0,Y_s]$ is tagged in state $q$ with block $(A,C,D_1,D_2)$ and that $\det(C;A_2,C_2)$ holds, and the hypothesis with Lemma~\ref{lem:trans} gives the consequent.
\end{proof}

\begin{proposition}\label{prop:sound}
If $\Phi_M$ holds, then $M$ halts from $(0,0,0)$.
\end{proposition}
\begin{proof}
Let $Y_0<Y_s$ be witnesses, put $Z_0=Y_s$ and, while $Z_j>Y_0$, let $Z_{j+1}$ be the pointer of $Z_j$; by Lemma~\ref{lem:clause}, $Z_0$ is tagged and each $Z_{j+1}>Y_0$ is tagged, with $Y_0\le Z_{j+1}<Z_j$. The sequence decreases strictly through powers of $\beta$ in $[Y_0,Y_s]$, so it reaches $Y_0$ after some $k\ge1$ steps, with $Z_1,\dots,Z_{k-1}$ tagged in states below $R-1$, $\mathrm{dec}(Z_{k-1})=f(0,0,0)$, which is defined as $0\ne R-1$, and $\mathrm{dec}(Z_j)=f(\mathrm{dec}(Z_{j+1}))$ for $j<k-1$. Hence $(0,0,0),\mathrm{dec}(Z_{k-1}),\dots,\mathrm{dec}(Z_0)$ is the run of $M$ from $(0,0,0)$, and its last configuration has state $R-1$.
\end{proof}

\section{Tag windows on the circle}\label{sec:und-avoid}
For $n\ge1$ the power of $\alpha$ in $(\beta^n,\alpha\beta^n]$ is $\alpha^{\lceil n\theta\rceil}$, since $n\theta$ is irrational, so the gap of $Y=\beta^n$ satisfies $(A-Y)/Y=\omega(\{n\theta\})$ with $\omega(t)=\alpha^{1-t}-1$, a decreasing bijection $(0,1)\to(0,\alpha-1)$ whose inverse $\omega^{-1}(x)=1-\log_\alpha(1+x)$ has derivative of absolute value between $1/(2\ln\alpha)$ and $1/\ln\alpha$ on $(0,1]$. For $e\ge0$ put $u_e=\log_\alpha(1+\beta^{-e})$ and $y_e=1-u_e=\omega^{-1}(\beta^{-e})$; as $v/2\le\ln(1+v)\le v$ for $0<v\le1$, $\beta^{-e}/(2\ln\alpha)\le u_e\le\beta^{-e}/\ln\alpha$. For a configuration $P=(q,c_1,c_2)$ put $|P|=6+R+c_1+c_2$ and
\[ \Pi_P=\beta^{-3-q}+\beta^{-4-R-c_1}+\beta^{-5-R-c_1-c_2}+[0,\beta^{-6-R-c_1-c_2}) , \]
an interval of length $\beta^{-|P|}$ inside $(0,2\beta^{-3})$, and for $d\ge1$ and $1\le e\le d$ let
\[ G_d(e,P)=\omega^{-1}(\beta^{-e}+\beta^{-d}\Pi_P),\quad \mathrm{Tag}_d=\bigcup_{e=1}^d\bigcup_P G_d(e,P),\quad T_d=\mathrm{Tag}_d-d\theta . \]
Since $\beta^{-e}+\beta^{-d}\Pi_P\subseteq(0,1]$, the set $G_d(e,P)$ is an interval of length between $\beta^{-d-|P|}/(2\ln\alpha)$ and $\beta^{-d-|P|}/\ln\alpha$; it lies below $y_e$ by a positive amount less than $\lambda_d=2\beta^{-d-3}/\ln\alpha$, and $u_e+\lambda_d\le\kappa_e=\beta^{1-e}/\ln\alpha$, so $G_d(e,P)\subseteq(1-\kappa_e,1)$ lies within $\kappa_e$ of $0$ on the circle.

\begin{lemma}\label{lem:corr}
Let $d\ge1$ and $Y=\beta^{n_0+d}$. Then $Y$ is tagged with pointer $\beta^{n_0+d-e}$ and $\mathrm{dec}(Y)=P$ iff $1\le e\le d$ and $\{(n_0+d)\theta\}\in G_d(e,P)$. Hence $Y$ is tagged iff $\{n_0\theta\}\in T_d$.
\end{lemma}
\begin{proof}
Let $A$ be the power of $\alpha$ in $(Y,\alpha Y]$, $g=A-Y$, $x=g/Y=\omega(\{(n_0+d)\theta\})$, $P=(q,c_1,c_2)$, $X_1=\beta^{n_0-4-R-c_1}$ and $X_2=\beta^{n_0-5-R-c_1-c_2}$. If $Y$ is tagged as stated, Lemma~\ref{lem:read}(a),(b) give $1\le e\le d$, $C=Y\beta^{-e}$ and $g=C+S_q+X_1+X_2+l$ with $0\le l<X_2/\beta$, so $x\in\beta^{-e}+\beta^{-d}\Pi_P$. Conversely let $x=\beta^{-e}+\beta^{-d}\Pi$ with $\Pi\in\Pi_P$ and $1\le e\le d$. Then $g=Y\beta^{-e}+S_q+X_1+X_2+l$ with $0\le l<X_2/\beta$, and $Y_0\Pi<2\beta^{n_0-3}\le(\beta-1)Y\beta^{-e}$, so $\det(Y;A,C)$ holds for $C=Y\beta^{-e}$ by Lemma~\ref{lem:read}(a), and the atoms of $\mathrm{Pat}_q(Y;A,C,X_1,X_2)$ hold. Since $g$ is an integer, so is $r_q$, and Lemma~\ref{lem:read}(b) gives $X_2\ge1$ with no hypothesis on $n_0$ beyond $n_0\ge2+R$; so $X_1,X_2\in\beta^\N$, and $Y$ is tagged in state $q$ with pointer $C$ and $\mathrm{dec}(Y)=P$. The last claim follows as $\{(n_0+d)\theta\}\equiv\{n_0\theta\}+d\theta$ modulo $1$.
\end{proof}

\begin{lemma}\label{lem:form}
There is a computable $C_U\ge1$ such that for all integers $m,e\ge1$, with $\delta(m)=\exp(-C_U(\ln(m+2))^2)$: (a) $\|m\theta+y_e\|\ge\delta(m)$; (b) $\|m\theta-y_e\|\ge\delta(m)$ unless $\beta^{m-e}(\beta^e+1)$ is a power of $\alpha$, in which case $m\theta\equiv y_e\pmod1$.
\end{lemma}
\begin{proof}
Put $r_e=1+\beta^{-e}$, a rational of height $\beta^e+1$; then $y_e\equiv-u_e$ and $m\theta\mp y_e\equiv(m\ln\beta\pm\ln r_e)/\ln\alpha$ modulo $1$, so with $k$ the integer nearest to the right side, $\|m\theta\mp y_e\|=|m\ln\beta\pm\ln r_e-k\ln\alpha|/\ln\alpha$ and $|k|\le(\theta+1)(m+1)$. If $u_e\le c_\mu m^{1-\mu}/2$, then \eqref{eq:measure} gives $\|m\theta\mp y_e\|\ge\|m\theta\|-u_e\ge c_\mu m^{1-\mu}/2$. Otherwise $\beta^e+1\le N_0:=\lceil2m^{\mu-1}/(c_\mu\ln\alpha)\rceil+1$, and Lemma~\ref{lem:baker} with $N=\lceil(\theta+1)(m+1)\rceil$ gives $\|m\theta\mp y_e\|\ge\exp(-c_B\ln N_0\ln N)/\ln\alpha$ unless the form vanishes; here $\ln N_0,\ln N\le c'\ln(m+2)$ for a computable $c'$. A computable $C_U\ge1$ makes $\delta(m)$ at most both lower bounds for every $m\ge1$. The form $m\ln\beta-\ln r_e-k\ln\alpha$ vanishes only if $\beta^{m+e}=(\beta^e+1)\alpha^k$, which is impossible: for $k<0$ the left side is larger, and for $k\ge0$ the number $\beta^e+1>1$, coprime to $\beta$, would divide $\beta^{m+e}$. The form $m\ln\beta+\ln r_e-k\ln\alpha$ vanishes iff $\beta^{m-e}(\beta^e+1)=\alpha^k$, and then $m\theta\equiv y_e$.
\end{proof}

\begin{lemma}\label{lem:hit}
Let $I\subseteq\R/\Z$ be an interval of length $\epsilon\in(0,1)$ and $m_0$ an integer. Then $\{m\theta\}\in I$ for some integer $m\in[m_0,m_0+L(\epsilon)]$, where $L(\epsilon)=(3/\epsilon)^\mu/c_\mu+3/\epsilon$.
\end{lemma}
\begin{proof}
By Dirichlet's theorem \cite{dirichlet}, for $Q=\lceil2/\epsilon\rceil$ some integer $1\le h\le Q$ has $\zeta:=\|h\theta\|<1/Q\le\epsilon/2$, and $\zeta\ge c_\mu h^{1-\mu}$ by \eqref{eq:measure}. The points $\{(m_0+jh)\theta\}$ for $0\le j\le J:=\lceil1/\zeta\rceil$ advance around the circle in one direction in steps of $\zeta$, and $J\zeta\ge1$, so one of them lies within $\zeta<\epsilon/2$ of the midpoint of $I$, hence in $I$. Finally $m_0+Jh\le m_0+(1/\zeta+1)h\le m_0+h^\mu/c_\mu+h$ and $h\le Q\le3/\epsilon$.
\end{proof}

\subsection*{Constants}
Let $\mu$, $c_\mu$ be as in \eqref{eq:measure}, $C_U$ and $\delta$ as in Lemma~\ref{lem:form}, and $L$ as in Lemma~\ref{lem:hit}; $\delta$, given by its formula for every real argument $m\ge1$, is decreasing, and $L$ grows as its argument shrinks. For an integer $N\ge1$ let $\ell(N)$ be the least integer $\ell\ge1$ with $4\beta^{-\ell}/\ln\alpha\le\delta(2N)$; it is nondecreasing in $N$, and $\ell(N)\le K_1(\ln(N+2))^2$ for a computable $K_1$.
\begin{lemma}\label{lem:constants}
There is a computable integer $C_A\ge2$, depending on $\alpha$, $\beta$ and $R$, such that for every integer $w\ge8$, with $N=\beta^{C_Aw}$, $\ell=\ell(N)$ and $\eta=\min\{1/(2R\ell^2),\beta^{-w-1}/(2\ln\alpha)\}$,
\begin{equation}\label{eq:CA}
2\kappa_N<\delta(2N),\quad 2\kappa_N<\delta\big(\ell(\beta^{C_A(w+1+2N)})\big),\quad 4\kappa_N\le\eta,\quad L(\eta/2)\le N .
\end{equation}
\end{lemma}
\begin{proof}
Put $x=C_Aw\ge8C_A$, so that $N=\beta^x\ge\max(w+1,C_A)$. Then $\ell\le K_1(2x\ln\beta)^2$, the argument of $\delta$ in the second inequality is at most $K_1(4C_AN\ln\beta)^2$ since $w+1+2N\le3N$ and $\ln(M+2)\le\ln M+1$ for $M\ge2$, and $L(\eta/2)\le(1+1/c_\mu)(6/\eta)^\mu$. So the first two inequalities of \eqref{eq:CA} follow from $2\beta^{1-N}/\ln\alpha<\exp(-C_U(K_2+4\ln N)^2)$, the third from $4\beta^{1-N}/\ln\alpha\le K_3x^{-4}$ and $8\beta^{w+2}\le\beta^N$, and the fourth from $(1+1/c_\mu)(K_4x^4)^\mu\le\beta^x$ and $(1+1/c_\mu)(12\beta^{w+1}\ln\alpha)^\mu\le\beta^{C_Aw}$, with computable $K_2,K_3,K_4$; here $K_2$ does not depend on $C_A$, because $N\ge C_A$ absorbs the factor $C_A^2$ in the argument of $\delta$ into $N^2$, and $K_3,K_4$ depend on $R$ through $\eta$. The three bounds without $w$ hold once $x\ge x_0$ for a computable $x_0$ independent of $C_A$, hence for every $w\ge8$ once $8C_A\ge x_0$; the bound $8\beta^{w+2}\le\beta^N$ holds for every $C_A\ge1$; the last bound holds once $C_A\ge2\mu+K_5$ for a computable $K_5$. A large enough computable $C_A$ meets all.
\end{proof}
The first term of $\eta$ is the length of the interval of Lemma~\ref{lem:base}, the second a lower bound for the length of a window $G_d(e,P)$ with $d+|P|\le w+1$, which Theorem~\ref{thm:place} passes from one step to the next. The first inequality is used in Lemma~\ref{lem:nest} to keep $\kappa_{e'}$ below $\delta(2N)/2$; the second in Theorem~\ref{thm:place} to meet the hypothesis of Lemma~\ref{lem:near} at the next step; the third in Lemma~\ref{lem:nest} to shorten $I$ by $\kappa_N$ at each end and keep half its length; the fourth in Lemma~\ref{lem:nest} to make Lemma~\ref{lem:hit} return within $N$ steps.

Lemmas~\ref{lem:near} and \ref{lem:nest} and Theorem~\ref{thm:place} follow \cite[Lemma~2.2]{hs}, built on the placement lemma \cite[Lemma~2.1]{hs}, restated as \cite[Lemma~17]{kno}, in which a window is chosen by measure from a dense sequence of intervals; here the window is prescribed by its level and configuration, and Lemma~\ref{lem:form} replaces the measure count. Lemma numbers for \cite{hs} refer to the arXiv version.

\begin{lemma}\label{lem:base}
For every integer $\ell\ge1$ some interval $I\subseteq\R/\Z$ of length at least $1/(2R\ell^2)$ meets no $T_d$ with $1\le d\le\ell$.
\end{lemma}
\begin{proof}
For $d\ge1$, $1\le e\le d$ and $q<R$ the interval $\omega^{-1}(\beta^{-e}+\beta^{-d-3-q}+\beta^{-d-4-R}(0,2))$, of length at most $2\beta^{-d-4-R}/\ln\alpha$, contains $G_d(e,(q,c_1,c_2))$ for all $c_1,c_2\ge0$. So the sets $T_d$ with $d\le\ell$ are covered by at most $R\ell^2$ intervals of total length at most $\sum_{d\ge1}2Rd\beta^{-d-4-R}/\ln\alpha\le4R\beta^{-4-R}/\ln\alpha<1/4$. The complement has measure above $3/4$ and at most $R\ell^2$ components, so one component is longer than $3/(4R\ell^2)$.
\end{proof}

\begin{lemma}\label{lem:near}
Let $1\le e_0\le d_0$, let $P'$ be a configuration and $\ell\ge1$ an integer with $2\kappa_{e_0}<\delta(\ell)$. Then $G_{d_0}(e_0,P')-d_0\theta$ meets no $T_d$ with $d_0<d\le\ell$.
\end{lemma}
\begin{proof}
Let $d_0<d\le\ell$, $m=d-d_0$, and suppose $G_{d_0}(e_0,P')+m\theta$ meets $G_d(e,P'')$ for some $1\le e\le d$ and some $P''$. The first set lies within $\kappa_{e_0}$ of $m\theta$ and the second within $\lambda_d\le\lambda_{d_0}<\kappa_{e_0}$ of $y_e$, so $\|m\theta-y_e\|<2\kappa_{e_0}<\delta(\ell)\le\delta(m)$, and Lemma~\ref{lem:form}(b) gives $m\theta\equiv y_e$. Then $G_{d_0}(e_0,P')+m\theta$ lies below $y_e$ by more than $u_{e_0}$ and less than $u_{e_0}+\lambda_{d_0}\le\kappa_{e_0}$, while $G_d(e,P'')$ lies below $y_e$ by less than $\lambda_d\le2\beta^{-d_0-4}/\ln\alpha<\beta^{-e_0}/(2\ln\alpha)\le u_{e_0}$. As $\kappa_{e_0}<1/2$ by hypothesis, the two sets are disjoint, a contradiction.
\end{proof}

\begin{lemma}\label{lem:nest}
Let $d_0\ge0$, let $P$ be a configuration, $w=d_0+|P|$, so $w\ge8$ as $|P|\ge6+R$ and $R\ge2$, $N=\beta^{C_Aw}$, $\ell=\ell(N)$, $\eta$ as in Lemma~\ref{lem:constants}, and let $I\subseteq\R/\Z$ be an interval of length at least $\eta$ meeting no $T_d$ with $d_0<d\le\ell$. Then some $e'\in[N,2N]$ makes $J=G_{d_0+e'}(e',P)-(d_0+e')\theta$ a subset of $I$ meeting no $T_d$ with $d_0<d<d_0+e'$.
\end{lemma}
\begin{proof}
Let $I^-$ be $I$ shortened by $\kappa_N$ at each end; by the third inequality of Lemma~\ref{lem:constants}, $|I^-|\ge|I|/2\ge\eta/2$ and, by the fourth, $L(|I^-|)\le N$, so Lemma~\ref{lem:hit} with $m_0=-(d_0+2N)$ gives an integer $i\in[m_0,m_0+N]$ with $\{i\theta\}\in I^-$. Put $e'=-i-d_0\in[N,2N]$. Since $G_{d_0+e'}(e',P)$ lies within $\kappa_{e'}\le\kappa_N$ of $0$, the set $J$ lies within $\kappa_N$ of $\{i\theta\}$, so $J\subseteq I$. Now let $d_0<d<d_0+e'$ and suppose $J$ meets $T_d$: then $G_{d_0+e'}(e',P)-m'\theta$ meets $G_d(e,P'')$ for $m'=d_0+e'-d\in[1,e')$, some $1\le e\le d$ and some $P''$. The first set lies within $\kappa_{e'}$ of $-m'\theta$ and the second within $\lambda_d$ of $y_e$, so $\|m'\theta+y_e\|\le\kappa_{e'}+\lambda_d$, while Lemma~\ref{lem:form}(a) gives $\|m'\theta+y_e\|\ge\delta(m')\ge\delta(2N)$. By the first inequality of Lemma~\ref{lem:constants}, $\kappa_{e'}\le\kappa_N<\delta(2N)/2$, so $4\beta^{-d-3}/\ln\alpha=2\lambda_d>\delta(2N)$, and by the choice of $\ell$ this means $d+3<\ell$. But $J\subseteq I$ meets no $T_d$ with $d_0<d\le\ell$.
\end{proof}
\begin{theorem}\label{thm:place}
Let $P_1,\dots,P_s$ be configurations, $s\ge1$, with $\big||P_j|-|P_{j-1}|\big|\le1$ for $1<j\le s$. There are an integer $n_0\ge2+R$ and integers $0=d_0<d_1<\dots<d_s$ such that, with $t_0=\{n_0\theta\}$, $t_0+d_j\theta\in G_{d_j}(d_j-d_{j-1},P_j)$ modulo $1$ for $1\le j\le s$ and $t_0\notin T_d$ for every $d<d_s$ not among the $d_j$.
\end{theorem}
\begin{proof}
Put $w_j=d_{j-1}+|P_j|\ge8$, $N_j=\beta^{C_Aw_j}$, $\ell_j=\ell(N_j)$ and let $\eta_j$ be the $\eta$ of Lemma~\ref{lem:constants} for $w=w_j$. Let $J_0$ be the interval of Lemma~\ref{lem:base} for $\ell=\ell_1$. For $j=1,\dots,s$ we choose $e_j\in[N_j,2N_j]$ and put $d_j=d_{j-1}+e_j$ and $J_j=G_{d_j}(e_j,P_j)-d_j\theta$, so that $J_j\subseteq J_{j-1}$ and $J_j$ meets no $T_d$ with $d_{j-1}<d<d_j$. Suppose $J_{j-1}$ has length at least $\eta_j$ and meets no $T_d$ with $d_{j-1}<d\le\ell_j$; for $j=1$ this holds as $1/(2R\ell_1^2)\ge\eta_1$. Lemma~\ref{lem:nest} with $d_0=d_{j-1}$, $P=P_j$ and $I=J_{j-1}$ gives $e_j$ as required. If $j<s$, then $|J_j|\ge\beta^{-d_j-|P_j|}/(2\ln\alpha)\ge\beta^{-w_{j+1}-1}/(2\ln\alpha)\ge\eta_{j+1}$, as $|P_{j+1}|\ge|P_j|-1$, and $w_{j+1}\le w_j+1+2N_j$, as $|P_{j+1}|\le|P_j|+1$ and $e_j\le2N_j$, so $2\kappa_{e_j}\le2\kappa_{N_j}<\delta(\ell_{j+1})$ by the second inequality of Lemma~\ref{lem:constants} and the monotonicity of $\ell$ and $\delta$; Lemma~\ref{lem:near} with $e_0=e_j\le d_j$ shows that $J_j$ meets no $T_d$ with $d_j<d\le\ell_{j+1}$, which is the hypothesis for $j+1$. Finally Lemma~\ref{lem:hit} with $m_0=2+R$ and $\epsilon=|J_s|\in(0,1)$ gives $n_0\ge2+R$ with $t_0\in J_s$. For each $j$, $t_0\in J_s\subseteq J_j$ gives $t_0+d_j\theta\in G_{d_j}(e_j,P_j)$ with $e_j=d_j-d_{j-1}$; and for $d<d_s$ not among the $d_j$ there is a $j$ with $d_{j-1}<d<d_j$, and $t_0\in J_j$ misses $T_d$.
\end{proof}

\section{Completeness and the proof of Theorem~\ref{thmA}}\label{sec:und-complete}
\begin{proposition}\label{prop:complete}
If $M$ halts from $(0,0,0)$, then $\Phi_M$ holds.
\end{proposition}
\begin{proof}
Let $P_0=(0,0,0)$, $P_j=f(P_{j-1})$, and let $s\ge1$ be the first index at which $P_s$ has state $R-1$. A step changes $c_1+c_2$ by at most one, so Theorem~\ref{thm:place} applies to $P_1,\dots,P_s$ and gives $n_0$ and $d_0<\dots<d_s$. Put $Y_0=\beta^{n_0}$, $n_j=n_0+d_j$ and $Y_s=\beta^{n_s}$; then $\beta^{2+R}\le Y_0<Y_s$. By Lemma~\ref{lem:corr}, $\beta^{n_j}$ is tagged with pointer $\beta^{n_{j-1}}$ and $\mathrm{dec}(\beta^{n_j})=P_j$ for $1\le j\le s$, and no other element of $(Y_0,Y_s]$ is tagged. So $Y_s$ is tagged in state $R-1$; the pointer of $\beta^{n_1}$ is $Y_0$ and $\mathrm{dec}(\beta^{n_1})=P_1=f(0,0,0)$; and for $j\ge2$ the pointer $\beta^{n_{j-1}}>Y_0$ of $\beta^{n_j}$ is tagged in the state of $P_{j-1}$, which is below $R-1$, with $f(P_{j-1})=P_j$. Lemma~\ref{lem:clause} gives $\Phi_M$.
\end{proof}

\begin{proof}[Proof of Theorem~\ref{thmA}]
Given $M$, read off $R$ and write down $\Phi_M$ as in \eqref{eq:PhiM}; the map is computable and the prefix is as stated. Propositions~\ref{prop:sound} and \ref{prop:complete} give the equivalence with halting.
\end{proof}
Corollary~\ref{cor:und-sigma} follows. The constants $\mu$, $c_\mu$, $c_B$, $C_U$ and $C_A$ enter only the completeness proof and only as existence claims; the sentence itself depends on $\alpha$, $\beta$ and $M$ alone. Multiplicative independence cannot be dropped: for $\alpha=\gamma^p$ and $\beta=\gamma^q$ both sorts are definable in $\langle\Z;0,1,<,+,\gamma^\N\rangle$, as $\gamma^{p\N}=\{x\in\gamma^\N:x\equiv1\pmod{\gamma^p-1}\}$, so the whole theory is decidable by Fact~\ref{fact:semenov} and no map as in Theorem~\ref{thmA} exists.
\begin{remark}\label{rem:und-order}
Nothing in the proof orders $\alpha$ against $\beta$. The number $\theta$ is irrational either way, $\alpha$ enters the sentence only through the atom $Y<A\le\alpha Y$, and the bound $|k|\le(\theta+1)(m+1)$ in the proof of Lemma~\ref{lem:form} allows $\theta>1$. So Theorem~\ref{thmA} applied to the pair $(\beta,\alpha)$ codes the run in powers of $\alpha$, with $A$ and $A_2$ ranging over $\beta^\N$.
\end{remark}

For the machine with the single instruction $\mathrm{INC}_1(0,1)$ and $R=2$ the least witnesses can be found by a finite computation. At a pair $(Y_0,Y_s)$ the sentence is a finite set of integer inequalities, because Lemma~\ref{lem:read}(a), (b) and (d) fix the universal variables at each $Y'\le Y_s$. A true $\Phi_M$ has $\mathrm{state}_{R-1}$ at $Y_s$, so $n_0$ is the exponent of the leading power of $\beta$ in $g-C$ at $Y_s$ plus $2+R$, and the search runs over $n_s$ alone. The least $n_s$ is $30126$ at $(\alpha,\beta)=(2,3)$, with $n_0=30125$, and $339$ at $(3,2)$, with $n_0=336$; the searches covered $n_s\le30126$ and $n_s\le400$.

\section{Open problems}\label{sec:open}

The inner block of Theorem~\ref{thmA} is not claimed minimal. A universal block may also hold an integer variable; whether the class with universal block $\forall y\in\beta^\N\,\forall w\,(y\le w<\beta y)$, an integer confined to the gap above a power, is decidable is open. Up to negation, the two-block classes stand as follows: a universal block with no power variable is decidable \cite{klnow}; one universal power of $\beta$ with any inner block is open; two universal powers of $\beta$ with five of $\beta$ and two of $\alpha$ inside are undecidable by Theorem~\ref{thmA}; and three blocks are undecidable \cite{klnow}.

\section*{Use of AI tools}
Language models drafted and revised text, proposed proof simplifications, wrote the code for the numerical checks and the Lean proofs, and refereed drafts. The author checked every statement and proof.

\bibliography{references}
\end{document}